\documentclass[11pt,reqno]{amsart}
\usepackage{amsmath,amssymb,amsthm}
\usepackage{esint}
\usepackage[hidelinks]{hyperref}
\hypersetup{
  pdftitle={A Liouville theorem for harmonic gradients in dimension three},
  pdfauthor={Guohuan Qiu, Jin Yan, Xingchen Zhou, Ruixuan Zhu}
}

\numberwithin{equation}{section}
\theoremstyle{plain}
\newtheorem{theorem}{Theorem}[section]
\newtheorem{lemma}[theorem]{Lemma}
\newtheorem{proposition}[theorem]{Proposition}

\theoremstyle{definition}

\theoremstyle{remark}
\newtheorem{remark}[theorem]{Remark}

\newcommand{\R}{\mathbb{R}}
\DeclareMathOperator{\tr}{tr}

\begin{document}

\title[A Liouville theorem]{\textbf{A Liouville theorem for harmonic gradients in dimension three}}
\author[G. Qiu]{Guohuan Qiu}
\address{Guohuan Qiu
\\
State Key Laboratory of Mathematical Sciences and Institute of
Mathematics, Academy of Mathematics and Systems Science, Chinese Academy of
Sciences, No. 55 Zhongguancun East Road, Beijing 100190, China}
\email{qiugh@amss.ac.cn}
\author[J. Yan]{Jin Yan}
 \address{Jin Yan
 \\
 Institute of Mathematics,
  Academy of Mathematics and Systems Science,
  Chinese Academy of Sciences,
  55 Zhongguancun East Road, Beijing 100190, China.}
\email{yanjin@amss.ac.cn}
\author[X. Zhou]{Xingchen Zhou}
 \address{Xingchen Zhou
 \\
 School of Mathematics and Statistics,
  Hainan University,
  Haikou 570228, China.}
\email{zxc3zxc4zxc5@stu.xjtu.edu.cn}
\author[R. Zhu]{Ruixuan Zhu}
\address{Ruixuan Zhu
\\
Institute for Theoretical Sciences, Westlake
University, Hangzhou, 310030, China.}
\email{zhuruixuan@westlake.edu.cn}

\thanks{The first author was supported by CAS Project for Young Scientists in Basic
Research, Grant No.~YSBR-031. The third and fourth authors acknowledge support from Grant No.~12661038
(National Natural Science Foundation of China).}
\date{}

\begin{abstract}
We prove that every entire harmonic function in $\mathbb{R}^3$
with nonsingular Hessian is a quadratic polynomial.
In view of Lewy's theorem, the same conclusion holds
if its gradient is locally one-to-one.
More generally, we establish a trichotomy for entire
harmonic functions in $\mathbb{R}^3$ according to the sign of the Hessian determinant. The key to the proof is a pair of sharp Jacobi inequalities
for the eigenvalues of the Hessian.
\end{abstract}
\maketitle

\section{Introduction}
It is well known that the derivative of a locally one-to-one
holomorphic function never vanishes. In 1936, Lewy~\cite{L36}
proved the striking fact that, in the plane, the Jacobian of a
locally one-to-one harmonic mapping also never vanishes. The
corresponding statement fails in higher dimensions. Indeed,
Wood~\cite{W} constructed the harmonic mapping
\[
F(x,y,z)=\left(x^3-3xz^2+yz,\; y-3xz,\; z\right),
\]
which is a global homeomorphism of $\mathbb{R}^3$ onto itself, yet its Jacobian determinant $\det DF=3x^2$ vanishes
on the plane $x=0$.

For gradients of harmonic functions, Lewy's theorem holds
in dimension three. In 1968, Lewy~\cite{L68}
proved that if $u$ is a harmonic function in a domain
$\Omega\subset\mathbb R^3$ and $Du$ is locally one-to-one,
then
\[
                    \det D^2u\ne 0
\]
in $\Omega$. Gleason and Wolff~\cite{GW} extended this
result to higher dimensions under the additional assumption that,
after possibly replacing $u$ by $-u$, $D^2u$ has at most one
negative eigenvalue throughout $\Omega$.
Recently, Li, Liu, and Ma~\cite{LLM} extended Lewy's theorem
to $p$-harmonic functions with nonvanishing gradient in
dimension three, for all $1<p<\infty$.
For an extension to quasilinear elliptic equations of the form
$a^{ij}(Du)u_{ij}=0$ in dimension three, see Liu and Shi~\cite{LS}.

Our original motivation came from the study of entire
solutions of the Hessian equations. Every smooth semiconvex
entire solution of $\sigma_2(D^2v)=1$ is quadratic.
In dimension three this follows from Yuan's Bernstein theorem
for special Lagrangian graphs~\cite[Theorem~1.3]{Y02}.
Shankar and Yuan~\cite[Theorem~1.1]{SY22} proved the result
in arbitrary dimensions. Without the semiconvexity
assumption, Warren~\cite{W16} constructed a
nonpolynomial entire solution in $\R^3$. In studying possible blow-up limits, we consider entire solutions of $\sigma_2(D^2v)=0$
in $\R^3$. Wherever $D^2v$ is
nonsingular, the Legendre transform $u$ of $v$ is locally
well defined and satisfies
\[
    \Delta u=\tr\big((D^2v)^{-1}\big)
    =\frac{\sigma_2(D^2v)}{\det D^2v}=0.
\]
We then ask whether a locally invertible harmonic
gradient on $\R^3$ is necessarily globally invertible
and, more generally, whether all such mappings can
be classified. Gleason and Wolff~\cite{GW} also proved that a
harmonic function in a domain in $\mathbb R^3$ with nonzero
constant Hessian determinant is a quadratic polynomial.
We show that the constancy assumption can be dropped
if the domain is the whole space.

\begin{theorem}\label{thm1}
Let $u$ be a harmonic function in $\R^3$ such that $\det D^2u\neq 0$ everywhere. Then $u$ must be a quadratic polynomial.
\end{theorem}

In view of Lewy's theorem~\cite{L68}, Theorem~\ref{thm1} implies that every locally one-to-one harmonic gradient on
$\mathbb R^3$ is an invertible affine map. In 1970, Titov~\cite{Tit70} obtained
the same conclusion for nonconstant harmonic gradients of
bounded distortion on $\R^3$. Astala and Manojlovi\'c~\cite[Theorem~1.1]{AM15} proved that if $u$ is
harmonic in the unit ball $B\subset\R^3$ and $Du$ maps $B$
quasiconformally onto itself, then $Du$ is bi-Lipschitz. A recent result of Kalaj and Zhu~\cite[Corollary~5.6]{KZ} states that every entire harmonic
quasiregular mapping of $\mathbb R^3$ into itself is affine.
In their proof, the bounded distortion assumption plays
an important role in obtaining polynomial growth of the
mapping. For harmonic gradients we impose no bound on
the distortion. The gradient assumption is essential. For instance,
\[
    F(x,y,z)=(x,y,z+x^2-y^2)
\]
is a nonaffine harmonic diffeomorphism of $\R^3$
with $\det DF\equiv1$ (see Kalaj and Zhu~\cite[Remark~5.3]{KZ}).

The dimension in Theorem~\ref{thm1} is also essential.
In $\R^2$, the function
$u(x)=e^{x_1}\cos x_2$ is harmonic and
\[
    \det D^2u=-e^{2x_1}<0.
\]
However, $Du$ is periodic in $x_2$ and hence is not
one-to-one. In dimensions $n\geq4$, even the global invertibility
of $Du$ does not imply that $u$ is a quadratic polynomial.
Indeed, let
\[
    u(x)=x_1x_3+x_2x_4+h(x_1,x_2)
    +\frac{1}{2}\sum_{i=5}^n(x_i^2-x_1^2),
\]
where $h$ is any nonquadratic entire harmonic function
in $\R^2$, for instance the one above, and the sum is
understood to be zero when $n=4$. Then $u$ is harmonic,
$\det D^2u\equiv1$ and $Du$ is a global diffeomorphism
of $\R^n$ onto itself. Notice that $D^2u$ has exactly
two negative eigenvalues everywhere.

We next consider what happens if $\det D^2u$ is
allowed to vanish. For a homogeneous harmonic polynomial of degree greater
than two in $\R^3$, Lewy~\cite{L38,L69} proved that its
Hessian determinant either vanishes identically or
changes sign. See also Segre~\cite{S} for a proof using
algebraic geometry. Mooney~\cite[Theorem~1.2 and Remark~1.7]{M}
obtained a related result for fractional degrees. In the $C^2$ case,
his theorem implies that if $P\in C^2(\R^n\setminus\{0\})$, $n\geq2$,
is homogeneous of degree $\alpha\in(0,1)$ and changes sign, then
$\det D^2P$ vanishes somewhere on $S^{n-1}$.

Gleason and Wolff~\cite{GW} proved that if
$P$ is a homogeneous harmonic polynomial of degree at
least three in $\R^n$, $n\geq3$, and $D^2P$ has at most
one negative eigenvalue at each point, then $P$ depends
on only two variables after a rotation of coordinates.
For a homogeneous polynomial, if its Hessian determinant
changes sign, it does so outside every ball. We show
that the same is true for any entire harmonic function
in $\R^3$, without any growth assumption at infinity.
More precisely, we have the following trichotomy.

\begin{theorem}\label{thm2}
Let $u$ be a harmonic function in $\R^3$. Then exactly one of the following holds.
\begin{enumerate}
    \item $\det D^2u\ne0$ in $\R^3$ and $u$ is a
    quadratic polynomial.
    \item $\det D^2u\equiv0$ in $\R^3$ and, after a
    rotation of coordinates,
    \[
        u(x)=h(x_1,x_2)+\ell(x_3),
    \]
    where $h$ is harmonic in $\R^2$ and $\ell$ is affine.
    \item The three sets $\{\det D^2u=0\}$, $\{\det D^2u>0\}$ and $\{\det D^2u<0\}$ are unbounded.
\end{enumerate}
\end{theorem}

In particular, if $\det D^2u$ does not change sign
outside a ball, then it is constant throughout $\R^3$.

We give the idea of the proof. If the third alternative
in Theorem~\ref{thm2} fails, $\det D^2u$ does not change
sign outside some ball. By Lewy's maximum principle~\cite{L68} and analyticity, either $\det D^2u\equiv0$
in $\R^3$ or $\det D^2u$ never vanishes outside that ball.

When $\det D^2u\equiv0$, Lewy~\cite{L68} showed that
the image of $Du$ is locally a minimal surface wherever
$D^2u$ has rank two (see also Gleason and Wolff~\cite{GW}).
Harvey and Lawson~\cite[Chapter~III, Theorem~4.13]{HL} gave a geometric
interpretation of this result in terms of special
Lagrangian submanifolds. For one-homogeneous solutions
of $\sigma_{n-2}(D^2v)=0$ in $\R^n$, Mooney~\cite[Remark~5.4]{MooneyQ} observed that the gradient
image is minimal at its regular points. In the entire case we show
that there is a fixed unit vector $e$ such that
$D^2u\,e\equiv0$. Thus the image of $Du$ lies in
an affine plane.

Suppose now that $\det D^2u$ never vanishes outside a ball.
In dimension three, since $\Delta u=0$, we may assume,
by replacing $u$ by $-u$ if necessary, that $D^2u$ has
exactly one negative eigenvalue outside the ball. This
is no longer true in higher dimensions. Denote the
eigenvalues of $D^2u$ by $\lambda_1\geq\lambda_2\geq\lambda_3$, where
\[
                \lambda_2>0>\lambda_3,\qquad -\lambda_3=\lambda_1+\lambda_2.
\]
Let $w:=\log|\det D^2u|$.
By Gleason and Wolff~\cite[Theorem~A]{GW},
\begin{equation*}
    \Delta w \leq 0.
\end{equation*}
Its spherical
mean is bounded above for large radii, a fact which
fails in dimension two. Since
\[
    2\log(-\lambda_3)=w-\log \lambda_2+\log\frac{-\lambda_3}{\lambda_1},\qquad
    1\leq\frac{-\lambda_3}{\lambda_1}\leq2,
\]
we need a lower bound for $\lambda_2$. A further difficulty
is that $\log(-\lambda_3)$ need not be subharmonic. Making use
of the relation $-\lambda_3=\lambda_1+\lambda_2$, we obtain the following two
sharp differential inequalities in the weak sense,
\begin{equation}\label{eq:jacobi-intro}
    \Delta \lambda_2^{1/3}\leq0,\qquad
    \Delta(\log(-\lambda_3)-2\log \lambda_2)\geq0.
\end{equation}

The first inequality in~\eqref{eq:jacobi-intro} is related,
via a local Legendre transform and a limiting argument,
to the Jacobi inequality of Warren and Yuan~\cite[Proposition~2.4]{WY09}
for the three-dimensional $\sigma_2$ equation.
In dimension three, Qiu derived Jacobi inequalities for the
prescribed scalar curvature equation~\cite{QiuS} and the
$\sigma_2$-Hessian equation~\cite{QiuH}.
For the special Lagrangian curvature equation, Qiu and
Zhou~\cite[Theorem~3.1]{QZ} established a Jacobi inequality
for $\log(H+J)$, where $H$ is the mean curvature and
$J$ is a dimensional constant.
We give a direct proof of both inequalities in
\eqref{eq:jacobi-intro} in Section~\ref{sec:jacobi}.

By comparison with the fundamental solution $|x|^{-1}$,
the first inequality gives $\lambda_2(x)\geq C|x|^{-3}$ for
$|x|$ large. It also gives an upper bound for the
spherical mean of $\lambda_2^{1/3}$. The second inequality,
together with the superharmonicity of $w$, then yields
\[
                 -\lambda_3(x)\leq C|x|^N \lambda_2(x)^2.
\]
Taking the sixth root and applying the interior $L^{1/6}$
estimate to the harmonic functions $u_{ij}$, we conclude
that $D^2u$ has polynomial growth. Hence $u$ is a
polynomial.

Finally, using again the lower bound for $\lambda_2$ and the
superharmonicity of $w$, we show that $\det D^2u$ is
constant. The conclusion follows from Gleason and
Wolff~\cite{GW}.

\section{The Jacobi Inequalities}\label{sec:jacobi}
Let $u$ be harmonic in a domain $\Omega\subset\R^3$
with $\det D^2u\neq 0$ in $\Omega$. Without loss of generality, we assume that $\det D^2u<0$ and the eigenvalues of $D^2u$ are $\lambda_1\geq\lambda_2>0>\lambda_3$, where $-\lambda_3=\lambda_1+\lambda_2$.

\begin{lemma}\label{lem:jacobi}
    Under the above assumptions, we have
\begin{equation}\label{eq:jacobi-12}
    \Delta \lambda_2^{1/3}\leq 0
\end{equation}
and
\begin{equation}\label{eq:jacobi-22}
    \Delta(\log(-\lambda_3)-2\log \lambda_2)\geq 0
\end{equation}
in the sense of distributions in $\Omega$.
Moreover, at points where $\lambda_1>\lambda_2$, we have
\begin{equation}\label{eq:jacobi-11}
    -\Delta\log \lambda_2\geq\frac13|\nabla\log \lambda_2|^2
\end{equation}
and
\begin{equation}\label{eq:jacobi-21}
    \Delta\log(-\lambda_3)\geq\frac{2\lambda_2}{\lambda_1}\Delta\log \lambda_2.
\end{equation}
\end{lemma}
\begin{proof}
Fix a point $x_0$ at which $\lambda_1>\lambda_2$. After a rotation of
coordinates, we may assume that
\[
    D^2u(x_0)=\operatorname{diag}(\lambda_1,\lambda_2,\lambda_3),
    \qquad \lambda_1>\lambda_2>0,\quad -\lambda_3=\lambda_1+\lambda_2.
\]
By the standard differentiation formulas for simple
eigenvalues (see Warren and Yuan~\cite[proof of Lemma~2.1]{WY09}), we have at $x_0$
\begin{equation}\label{eq1-1}
    \partial_k\lambda_i=u_{iik}
\end{equation}
and
\[
    \partial_{kk}\lambda_i
    =u_{iikk}+2\sum_{j\ne i}
    \frac{u_{ijk}^2}{\lambda_i-\lambda_j}.
\]
Since $u$ is harmonic, summing over $k$ gives
\begin{equation}\label{eq1-2}
    \Delta\lambda_i
    =2\sum_k\sum_{j\ne i}
    \frac{u_{ijk}^2}{\lambda_i-\lambda_j}.
\end{equation}
By~\eqref{eq1-1} and~\eqref{eq1-2},
\begin{equation}\label{eq1-5}
\begin{aligned}
    -\lambda_2^2\Delta\log \lambda_2 & = |\nabla \lambda_2|^2-\lambda_2\Delta \lambda_2\\
    &=\sum_{k=1}^3 u_{22k}^2+2\lambda_2\sum_{k=1}^3
    \left(
        \frac{u_{12k}^2}{\lambda_1-\lambda_2}
        -\frac{u_{23k}^2}{\lambda_2-\lambda_3}
    \right).
\end{aligned}
\end{equation}
Using $-\lambda_3=\lambda_1+\lambda_2$ and $\lambda_1>\lambda_2$,
since $u_{233}=-u_{222}-u_{112}$, by the Cauchy--Schwarz inequality,
\begin{equation*}
    \frac{u_{233}^2}{\lambda_2-\lambda_3}
    \le \frac{u_{222}^2}{3\lambda_2}+\frac{u_{112}^2}{\lambda_1-\lambda_2}.
\end{equation*}
Substituting this inequality back into~\eqref{eq1-5} and noting that the coefficient of $u_{123}^2$ is positive, we obtain
\begin{equation}\label{eq1-6}
    -\lambda_2^2\Delta\log \lambda_2
    \ge \frac13 u_{222}^2
        +\frac{-\lambda_3}{\lambda_1-\lambda_2}u_{122}^2
        +\frac{\lambda_1}{\lambda_2-\lambda_3}u_{223}^2.
\end{equation}
Since $\lambda_1>\lambda_2>0$ and $-\lambda_3=\lambda_1+\lambda_2$, this actually gives
\begin{equation*}
 -\lambda_2^2\Delta \log \lambda_2\ge \frac{1}{3}|\nabla \lambda_2|^2.
\end{equation*}
Dividing by $\lambda_2^2$ proves~\eqref{eq:jacobi-11}.

By~\eqref{eq1-1} and~\eqref{eq1-2},
\begin{equation}\label{eq2-1}
    \lambda_3^2\Delta\log(-\lambda_3)
    =-2\lambda_3\sum_{k=1}^3
    \left(
        \frac{u_{23k}^2}{\lambda_2-\lambda_3}
        +\frac{u_{13k}^2}{\lambda_1-\lambda_3}
    \right)
    -\sum_{k=1}^3 u_{33k}^2.
\end{equation}
By the Cauchy-Schwarz inequality,
\begin{equation*}
    \frac{u_{333}^2}{-2\lambda_3}
    \le \frac{u_{223}^2}{\lambda_2}
    +\frac{u_{113}^2}{\lambda_1-\lambda_3}.
\end{equation*}
Substituting this inequality into~\eqref{eq2-1} and noting
that the coefficients of $u_{123}^2$, $u_{133}^2$ and
$u_{233}^2$ are positive, we obtain
\begin{equation*}
    \lambda_3^2\Delta\log(-\lambda_3)\ge -\frac{2\lambda_3^2}{\lambda_2(\lambda_2-\lambda_3)}u_{223}^2.
\end{equation*}
With~\eqref{eq1-6}, it gives
\begin{equation*}
    \Delta\log(-\lambda_3)
    \ge -\frac{2}{\lambda_2(\lambda_2-\lambda_3)}u_{223}^2
    \ge \frac{2\lambda_2}{\lambda_1}\Delta\log \lambda_2,
\end{equation*}
which proves~\eqref{eq:jacobi-21}.
Since $\Delta\log \lambda_2\leq 0$ and $\lambda_1>\lambda_2$,
\eqref{eq:jacobi-22} follows immediately
from~\eqref{eq:jacobi-21}.

At points where $\lambda_1=\lambda_2$, we use a touching argument
similar to the one used by Wang and Yuan~\cite[proof of Proposition~2.1]{WY14}.
Fix such a point $x_0$ and assume that
\[
    D^2u(x_0)=\operatorname{diag}(\lambda_1,\lambda_2,\lambda_3),
    \qquad -\lambda_3=2\lambda_2.
\]
Since $\lambda_3$ is a simple eigenvalue, $\lambda_3$ is smooth near
$x_0$ and~\eqref{eq2-1} still holds at $x_0$.

Suppose that a $C^2$ function $\varphi$ touches
$\lambda_2^{1/3}$ from below at $x_0$.
Near $x_0$, choose a smooth orthonormal frame $e_1,e_2$ for
the positive spectral subspace of $D^2u$ such that
$e_1(x_0)=(1,0,0)$ and $e_2(x_0)=(0,1,0)$.
Let $v=se_1+te_2$ for $s,t\in\R$ with $s^2+t^2=1$.
Since
\begin{equation*}
   \langle D^2u\,v,v\rangle\geq \lambda_2\geq\varphi^3
\end{equation*}
with equality at $x_0$, differentiating at $x_0$ gives
\[
    s^2u_{11k}+2stu_{12k}+t^2u_{22k}
    =\partial_k(\varphi^3).
\]
As the right-hand side is independent of $s,t$, we have
\[
    u_{11k}=u_{22k},\qquad u_{12k}=0,
    \qquad k=1,2,3.
\]
By symmetry and $\Delta u=0$, we have $u_{113}=u_{223}=d$ and $u_{333}=-2d$ for some $d\in\R$, while all other third derivatives vanish.
By~\eqref{eq2-1}, we obtain at $x_0$
\begin{equation}\label{eq:jacobi-equal}
    \Delta\log(-\lambda_3)
    =-\frac{d^2}{3\lambda_2^2}
    =-\frac13|\nabla\log(-\lambda_3)|^2.
\end{equation}
Since $\lambda_2\leq -\lambda_3/2$ with equality at $x_0$,
$\varphi$ also touches $(-\lambda_3/2)^{1/3}$ from below at $x_0$.
Hence
\[
    \Delta\varphi\leq\Delta(-\lambda_3/2)^{1/3}=0.
\]

Similarly, if a $C^2$ function $\psi$ touches
$\log(-\lambda_3)-2\log \lambda_2$ from above at $x_0$, then
$(-\lambda_3 e^{-\psi})^{1/6}$ touches $\lambda_2^{1/3}$ from below
at $x_0$. Thus~\eqref{eq:jacobi-equal} still holds.
Since $\psi$ also touches $2\log 2-\log(-\lambda_3)$ from above
at $x_0$, we have
\[
    \Delta\psi\geq-\Delta\log(-\lambda_3)\geq0.
\]
This proves~\eqref{eq:jacobi-12} and~\eqref{eq:jacobi-22}
in the viscosity sense and hence in the sense of
distributions in $\Omega$ (see Ishii~\cite[Theorem~1]{Ishii95}).
\end{proof}

\begin{remark}
The constants $1/3$ and $2$ in~\eqref{eq:jacobi-intro} are optimal.
For $0<t<1$, consider the harmonic polynomial
\[
\begin{aligned}
    u(x)={}&\frac12\big(tx_1^2+x_2^2-(1+t)x_3^2\big)\\
    &+\frac{x_3}{6}\big(3tx_1^2+3(t+2)x_2^2-2(t+1)x_3^2\big).
\end{aligned}
\]
At the origin, $\lambda_1=1$, $\lambda_2=t$ and $\lambda_3=-(1+t)$.
A direct computation gives
\[
    \Delta \lambda_2^\alpha
    =\alpha t^\alpha\left(\alpha-\frac{1}{2t+1}\right),
    \qquad
    \Delta(\log(-\lambda_3)-\beta\log \lambda_2)
    =\frac{\beta-2t}{2t+1}.
\]
Letting $t\to1^-$, we see that the exponent $1/3$
cannot be increased and the coefficient $2$ cannot
be decreased.
\end{remark}

The above two Jacobi inequalities allow us to derive a growth estimate for $D^2u$.

\begin{proposition}\label{prop:growth}
    Let $u$ be harmonic in an exterior domain
    $\Omega\subset\R^3$ with $\det D^2u\neq 0$ in $\Omega$.
    Then there exist constants $C,N>0$ such that
    \begin{equation}\label{eq:growth}
        |D^2u(x)|\leq C|x|^N
    \end{equation}
    for all sufficiently large $|x|$.
\end{proposition}

\begin{proof}
Choose $R_0>0$ such that
$\R^3\setminus\overline{B}_{R_0}\subset\Omega$.
Without loss of generality, we assume that
$\det D^2u<0$ in $\Omega$.
Since $\lambda_2^{1/3}$ is positive and superharmonic in
$\R^3\setminus\overline{B}_{R_0}$, comparison with
the fundamental solution gives
\begin{equation}\label{eq:growth-1}
    \lambda_2^{1/3}(x)\geq\frac{1}{C|x|},
    \qquad |x|\geq r_0,
\end{equation}
where $r_0>R_0$ is fixed.

Let $w=\log|\det D^2u|$. Then $w$ is superharmonic wherever
$\det D^2u\neq 0$ by Gleason and Wolff~\cite[Theorem~A]{GW}.
Recall that the average of a superharmonic function on $\partial B_r$ is bounded from above for all sufficiently large $r$.
Thus we obtain
\begin{equation}\label{eq:mean-1}
    \fint_{\partial B_r}\lambda_2^{1/3}\leq C,
\end{equation}
and
\begin{equation}\label{eq:mean-2}
 \fint_{\partial B_r}w\leq C
\end{equation}
for $r\ge r_0$.
Moreover, since $-\lambda_3>\lambda_1\geq\lambda_2>0$, by~\eqref{eq:growth-1},
\begin{equation}\label{eq:growth-3}
    w=\log(-\lambda_1\lambda_2\lambda_3)\geq 3\log \lambda_2
    \geq -9\log|x|-C,\qquad |x|\geq r_0.
\end{equation}
Integrating~\eqref{eq:mean-2} with respect to the radius and using~\eqref{eq:growth-3}, we obtain
for sufficiently large $R$,
\begin{equation}\label{eq:growth-4}
    \fint_{B_{2R}\setminus\overline{B}_{R/2}}w^+
    =\fint_{B_{2R}\setminus\overline{B}_{R/2}}w+\fint_{B_{2R}\setminus\overline{B}_{R/2}}w^-
    \leq C\log R,
\end{equation}
where $w^\pm=\max\{\pm w,0\}$.

For any $x\in\partial B_R$, by Lemma~\ref{lem:jacobi}
and the mean value inequality, we have
\begin{equation*}
\begin{aligned}
    \log(-\lambda_3(x))-2\log \lambda_2(x)
    &\leq \fint_{B_{R/2}(x)}(\log(-\lambda_3)-2\log \lambda_2)\\
    &=\frac12\fint_{B_{R/2}(x)}
    \left(w-5\log \lambda_2+\log\frac{-\lambda_3}{\lambda_1}\right)\\
    &\leq C\log R,
\end{aligned}
\end{equation*}
where in the last inequality we used
\eqref{eq:growth-1} and \eqref{eq:growth-4}.
Consequently, for some $N>0$,
\begin{equation}\label{eq:growth-5}
    -\lambda_3(x)\leq CR^N\lambda_2(x)^2,\qquad |x|=R.
\end{equation}
Since $|D^2u|^2=\lambda_1^2+\lambda_2^2+\lambda_3^2\leq 2\lambda_3^2$, it follows
from~\eqref{eq:growth-5} and~\eqref{eq:mean-1} that
\begin{equation*}
    \fint_{B_{2R}\setminus\overline{B}_{R/2}}|D^2u|^{1/6}
    \leq CR^{N/6}\fint_{B_{2R}\setminus\overline{B}_{R/2}}\lambda_2^{1/3}
    \leq CR^{N/6}.
\end{equation*}
Since each entry of $D^2u$ is harmonic, $|D^2u|$ is
subharmonic. For any $x\in\partial B_R$, the local
$L^p$ estimate for nonnegative subharmonic functions
with $p=1/6$ (see, for instance,
\cite[Theorem~1.1]{KM12}) gives
\begin{equation*}
\begin{aligned}
    |D^2u(x)|
    &\leq C\left(\fint_{B_{R/2}(x)}
    |D^2u|^{1/6}\right)^6\\
    &\leq C\left(\fint_{B_{2R}\setminus\overline{B}_{R/2}}|D^2u|^{1/6}\right)^6\\
    &\leq CR^N.
\end{aligned}
\end{equation*}
This proves~\eqref{eq:growth}.
\end{proof}

\section{Proof of the Theorems}

\begin{proposition}\label{prop}
    Let $u$ be harmonic in $\R^3$.
    If the zero set of $\det D^2u$ is bounded,
    then $u$ is a quadratic polynomial.
\end{proposition}

\begin{proof}
Let $\Omega$ be the unbounded component of
$\{\det D^2u\neq 0\}$.
Applying Proposition~\ref{prop:growth} to $u$ in $\Omega$,
we obtain
\begin{equation*}
    |D^2u(x)|\leq C|x|^N
\end{equation*}
for all sufficiently large $|x|$.
Since each entry of $D^2u$ is harmonic in $\R^3$,
by the interior derivative estimates for harmonic functions,
we have
\begin{equation*}
    \sup_{B_{R/2}}|D^{k+2}u|
    \leq\frac{C_k}{R^k}\sup_{B_R}|D^2u|
    \leq C_kR^{N-k}
\end{equation*}
for sufficiently large $R$.
Taking an integer $k>N$ and letting $R\to\infty$,
we conclude that $u$ is a polynomial.

We next show that $\det D^2u$ is constant.
Since $\det D^2u$ is a polynomial of some degree $m$,
we have
\begin{equation*}
    \lim_{R\to\infty}\frac{\log|\det D^2u(R\xi)|}{\log R}=m
\end{equation*}
for almost every $\xi\in\mathbb S^2$.
Recall that $w=\log|\det D^2u|$.
By~\eqref{eq:growth-3}, we have
\begin{equation*}
    w(R\xi)\geq -9\log R-C
\end{equation*}
for all $\xi\in\mathbb S^2$ and sufficiently large $R$. Thus $w(R\xi)/\log R$ is uniformly bounded from below
for all sufficiently large $R$.
Hence, by Fatou's lemma and~\eqref{eq:mean-2},
\begin{equation*}
\begin{aligned}
    m
    &=\fint_{\mathbb S^2}
    \lim_{R\to\infty}\frac{w(R\xi)}{\log R}\,d\xi\\
    &\leq\liminf_{R\to\infty}
    \frac{1}{\log R}\fint_{\partial B_R}w\\
    &\leq 0.
\end{aligned}
\end{equation*}
Thus $m=0$ and $\det D^2u$ is a nonzero constant.
The conclusion follows from Gleason and Wolff~\cite{GW}.
\end{proof}

\begin{proof}[Proof of Theorem~\ref{thm1}]
Apply Proposition~\ref{prop} with empty zero set.
\end{proof}

\begin{proof}[Proof of Theorem~\ref{thm2}]
Suppose that (3) does not hold. If $\det D^2u$ took both signs
outside every ball, it would also vanish outside every ball
by connectedness. Hence $\det D^2u$ does not change sign
outside some ball. By Lewy's maximum principle~\cite{L68}
and analyticity, either $\det D^2u$ never vanishes outside
that ball or $\det D^2u\equiv0$ in $\R^3$.
In the former case, (1) follows from
Proposition~\ref{prop}.

Suppose now that $\det D^2u\equiv0$ in $\R^3$. If $u$ is affine,
then (2) is immediate. Otherwise, since $\Delta u=0$,
$D^2u$ has rank two in some ball $B$.
By Lewy~\cite{L68} (see also~\cite{GW}),
shrinking $B$ if necessary, $M=Du(B)$ is a minimal
surface. Let $\nu$ be a smooth unit normal to $M$ and
let $v(x)=\nu(Du(x))$. Then $D^2u\,v=0$ and $Dv=D\nu\, D^2u$.
In particular, $D_vv=0$. Thus the integral curves of $v$
are straight lines and
\begin{equation}\label{eq3-3}
    Du(x+tv(x))=Du(x)
\end{equation}
for $x\in B$ and small $t$, and hence for all $t\in\R$
by analyticity.

Fix $x\in B$ and let $V=v(x)^\perp=T_{Du(x)}M$.
Denote by $A(t)$ the restriction of $D^2u(x+tv(x))$
to $V$ and by $S$ the restriction of $D\nu(Du(x))$
to $V$. Differentiating~\eqref{eq3-3} with respect to
$x$ in the directions of $V$, we obtain
\begin{equation}\label{eq3-4}
    A(t)(I+tSA(0))=A(0).
\end{equation}
Since each $u_{ij}$ is harmonic in $\R^3$, its expansion about $x$
in homogeneous harmonic polynomials converges on every ball
centered at $x$ (see Axler, Bourdon, and Ramey~\cite[Corollary~5.34]{ABR}).
Restricting this expansion to the line $x+tv(x)$ gives a power
series in $t$ with infinite radius of convergence. Thus every entry
of $A(t)$ extends to an entire function of $t\in\mathbb C$.
Hence~\eqref{eq3-4} holds for all $t\in\mathbb C$.
Since $\det A(0)\neq 0$, the polynomial $\det(I+tSA(0))$
has no zero in $\mathbb C$ and must be constant.
In particular,
\[
    \det S\det A(0)=0,
\]
which gives $\det S=0$. On the other hand, since $M$
is minimal, $\operatorname{tr}S=0$. Hence $S=0$.

It follows that $\nu$ is constant on $M$. Thus there
is a fixed unit vector $e$ such that $D^2u\,e=0$ in $B$
and hence in $\R^3$ by analyticity. After a rotation,
we may assume that $e=e_3$. Then $u_3$ is constant,
which gives (2).
\end{proof}

\section*{Statement on the use of AI}

While studying the rigidity of entire solutions of Hessian
equations with the help of GPT-6.3 Astra, we came across
a weaker version of Theorem~\ref{thm1}. To our surprise,
we could find neither a proof of Theorem~\ref{thm1} in
the literature nor any indication that it had been
formulated as a conjecture or posed as an open problem.
Given the simplicity of the statement and our familiarity
with Jacobi inequalities from our previous work, we felt
a certain responsibility to write up the proof carefully.
In particular, GPT-6.3 Astra helped us discover the two
Jacobi inequalities in \eqref{eq:jacobi-intro}, which are
the key to the proof. We have carefully verified both
inequalities and take full responsibility for the
mathematical content of this paper.

\end{document}